\documentclass[11pt]{article}

\usepackage[letterpaper,margin=1in]{geometry}
\usepackage{setspace}
\usepackage{amsmath,amssymb,amsthm}
\usepackage{mathtools}
\usepackage{newtxtext,newtxmath}
\usepackage{enumitem}
\usepackage{tabularx}
\usepackage{microtype}
\usepackage{fancyhdr}
\usepackage{titlesec}

\renewenvironment{abstract}{%
  \begin{center}%
    {\bfseries\abstractname\vspace{-.5em}\vspace{0pt}}%
  \end{center}%
  \begin{list}{}{%
    \setlength{\leftmargin}{0pt}%
    \setlength{\rightmargin}{0pt}%
    \setlength{\listparindent}{1.5em}%
    \setlength{\itemindent}{\listparindent}%
    \setlength{\parsep}{0pt plus 1pt}%
  }%
  \item\relax
  \normalsize
}{%
  \end{list}%
}
\titlespacing*{\section}{0pt}{10pt plus 2pt minus 2pt}{6pt plus 2pt minus 2pt}
\titlespacing*{\subsection}{0pt}{8pt plus 2pt minus 2pt}{4pt plus 2pt minus 2pt}
\titlespacing*{\subsubsection}{0pt}{6pt plus 2pt minus 2pt}{4pt plus 2pt minus 2pt}
\setlist{noitemsep, topsep=4pt, partopsep=0pt, parsep=0pt}
\fancypagestyle{sts}{%
  \fancyhf{}

  \fancyfoot[R]{\thepage}
}

\theoremstyle{plain}
\newtheorem{theorem}{Theorem}[section]
\newtheorem{proposition}[theorem]{Proposition}
\newtheorem{lemma}[theorem]{Lemma}
\newtheorem{corollary}[theorem]{Corollary}

\theoremstyle{definition}
\newtheorem{definition}[theorem]{Definition}

\theoremstyle{remark}
\newtheorem{remark}[theorem]{Remark}

\theoremstyle{definition}

\newcommand{\N}{\mathbb{N}}
\newcommand{\Z}{\mathbb{Z}}
\newcommand{\Lang}{\mathcal{L}}
\newcommand{\Th}{\mathrm{Th}}
\newcommand{\op}{\mathrm{odd}}
\newcommand{\vtwo}{v_2}

\newcommand{\Step}{\mathrm{Step}}
\newcommand{\Transient}{\mathrm{Transient}}
\newcommand{\OddCore}{\mathrm{OddCore}}
\newcommand{\Powtwo}{\mathrm{Pow}_2^{*}}
\newcommand{\Valtwo}{\mathrm{Val}_2^{*}}
\newcommand{\Seed}{\mathrm{Seed}}
\newcommand{\Target}{\mathrm{Target}}
\newcommand{\Ee}{\mathrm{E}}
\newcommand{\Pthree}{\mathrm{P}_3}

\newcommand{\orb}{\mathrm{orb}}

\begin{document}

\begin{titlepage}
\thispagestyle{empty}
\centering
\vspace*{\fill}
{\LARGE\bfseries Multiplication Is Definable from Addition\\[0.35em]
 and Collatz Reachability\par}
\vspace{2.5em}
{\large Madhav Dhiman\par}
\vspace{1.5em}
{}
\vspace*{\fill}
\end{titlepage}

\clearpage
\thispagestyle{empty}
\begin{abstract}
The Collatz map sends $n$ to $n/2$ when $n$ is even and to $3n+1$ when $n$ is odd. The Collatz reachability relation $R(x,y)$ holds when $x$ reaches $y$ through iteration of the map. The Collatz Conjecture, open since the 1930s, states that every positive integer reaches $1$ through iteration of the Collatz map. Since 1972, mathematicians have produced undecidability results about Collatz-like
functions, though none pertain to the canonical map. To our knowledge, this paper gives the first
undecidability result pertaining to the canonical Collatz map: we prove that multiplication is
first-order definable in the structure $\mathfrak{R}=(\N;0,1,+,\leq,R).$ Consequently, $\Th(\mathfrak{R})$ is Turing-equivalent to true arithmetic and undecidable. This guarantees the existence of first-order sentences involving Collatz reachability that are unprovable in sound effectively axiomatized systems like Peano Arithmetic or ZFC. Since this conclusion
applies to the complete theory $\Th(\mathfrak{R})$, it does not settle independence for particular
sentences belonging to the theory, meaning that we do not prove the Collatz Conjecture to be
undecidable. Using dynamical properties of the Collatz map, we construct logical formulas in the language of $\mathfrak{R}$ that
define both the $2$-adic valuation function and the powers of $3$. After this, we apply B\`es'
theorem to prove that multiplication is definable in $\mathfrak{R}$. All of our results are
unconditional: no assumptions are made about the existence of nontrivial cycles, divergent
trajectories, or the truth of the Collatz Conjecture.
\end{abstract}

\clearpage
\pagestyle{sts}
\setcounter{page}{1}

\section{Introduction}
\label{sec:intro}

\subsection{Background, Motivation, and Results}
\label{sec:background}

The Collatz map $T\colon\N\to\N$ is defined by
\[
T(n)=
\begin{cases}
n/2, & \text{if $n$ is even},\\
3n+1, & \text{if $n$ is odd},
\end{cases}
\qquad
\N=\{0\}\cup\Z^{+}.
\]
Starting from $7$, the map gives
\[
\begin{aligned}
7&\to22\to11\to34\to17\to52\to26\to13\to40\to20\\
 &\to10\to5\to16\to8\to4\to2\to1\to4\to2\to1.
\end{aligned}
\]
The Collatz Conjecture, open since the 1930s \cite{lagarias85,lagarias10}, states that every
positive integer reaches the $4,2,1$ cycle; equivalently, every positive integer reaches $1$.

Most approaches to the conjecture are number-theoretic or dynamical. In 1976 Terras
\cite{terras76} and independently in 1977 Everett \cite{everett77} proved that almost every
positive integer eventually reaches a smaller value. In 1993, Eliahou \cite{eliahou93} obtained
lower bounds on nontrivial cycle lengths, proving, under the convention used in that paper, that a
nontrivial cycle must contain at least $17{,}087{,}915$ elements. Krasikov and Lagarias
\cite{kl03} showed in 2003 that, for all sufficiently large $x$, the number of integers below $x$
which reach $1$ is at least $x^{0.84}$. In 2022 Terence Tao \cite{tao22} proved that almost all
orbits attain almost bounded values. Using computation, the conjecture has been verified for all
starting values below $2^{71}$ in 2025 \cite{barina25}. Despite this progress, a complete proof of
the conjecture still eludes researchers. Lagarias \cite{lagarias10} attributes this to the
pseudorandomness of the Collatz map, which ``deprives us of any obvious mechanism to prove [the conjecture],
since mathematical arguments exploit the existence of structure, rather than its absence.''

Rather than trying to prove the conjecture true or false, a separate question is whether the
Conjecture is decidable. Proving that Collatz was undecidable would serve to prove that no sound, effectively axiomatized
formal system can settle the conjecture. In other words, relative to every such formal system, the
Collatz Conjecture is neither provable nor disprovable. The pursuit of this question has led to a
separate line of work analyzing the conjecture through computability rather than number theory.

In 1972 Conway \cite{conway72} considered a family of ``Collatzian'' functions that multiply by a
rational constant on each residue class modulo a fixed integer. He proved that over this family it
is algorithmically undecidable whether a given map eventually sends every starting value of the
form $2^k$ to $1$. The limitation of this work was that Conway's family of functions was linear
rather than affine; hence, it did not include the canonical Collatz map. In 2007, Kurtz and Simon
\cite{ks07} improved Conway's work by proving that it is undecidable whether every positive
integer reaches $1$ for a family of affine maps that includes the canonical Collatz map.

Both papers have a key limitation. Since they establish undecidability over a family of maps,
their results do not automatically imply undecidability about specific members of the family,
including the canonical Collatz map. Consequently, there are no known undecidability results regarding the canonical Collatz map, and the question of whether the Collatz Conjecture
is undecidable remains open. In a 2010 survey Lagarias \cite{lagarias10} observed that ``it is
currently unknown whether the $3x+1$ problem is itself undecidable; however, no method is
currently known to approach this question.''

To our knowledge, this paper provides the first undecidability result pertaining to the canonical
Collatz map. We examine the Collatz reachability relation $R(x,y)$, a binary relation that is true
exactly when $y$ is reachable from $x$ by iterating the Collatz map (e.g., $R(7,1)$ is true). By
combining tools from model theory and arithmetic dynamics, we prove that multiplication is
first-order definable in the structure
\[
\mathfrak{R}=(\N;0,1,+,\le,R).
\]

This means that the first-order theory of $\mathfrak{R}$ is Turing-equivalent to true arithmetic; as a
result, every first-order statement of arithmetic can be translated to an equivalent statement in
$\mathfrak{R}$ using only addition, order, and Collatz reachability. Ultimately, this proves that no
sound, effectively axiomatized formal system (such as Peano Arithmetic or ZFC) can settle every statement in $\mathfrak{R}$: relative
to every such formal system, there exist statements about the canonical Collatz map that are
neither provable nor disprovable. This conclusion pertains to the full theory of $\mathfrak{R}$ and
does not establish that the Collatz Conjecture,
\[
\forall x\,\bigl(x\ge1\to R(x,1)\bigr),
\]
is independent. However, this result lays the groundwork for researchers to identify the fragment
of $\mathfrak{R}$ in which undecidability first appears, and a method that has the potential to settle
the decidability of the conjecture. Both are explained in detail in Section~\ref{sec:future} (Future Work).

\subsection{Structure of the Paper}
\label{sec:structure}

Section~\ref{sec:prelim} covers the preliminaries and formal definitions required to understand the
paper. Section~\ref{sec:overview} gives a brief overview of our approach to proving that the
first-order theory of $\mathfrak{R}$ is Turing-equivalent to true arithmetic. Sections 4 and 5 establish the elementary predicates and cycle properties used throughout the paper. Section~\ref{sec:val2part} contains the first
part of the proof: defining the $2$-adic valuation function using Collatz reachability.
Section~\ref{sec:p3} contains the second part of the proof: defining the infinite set of powers of
$3$ using Collatz reachability. Section~\ref{sec:main} combines these halves to prove the main
undecidability result. Section~\ref{sec:future} details future work.

\section{Preliminaries}
\label{sec:prelim}
The proofs in this paper are rooted in concepts from mathematical logic, specifically Model Theory. Though we will provide high-level explanations for these concepts in the preliminaries sections, we refer the reader to Marker \cite{marker02} if they want a more thorough understanding.
\subsection{Features of the Collatz Map}

\begin{definition}[Collatz map]
\label{def:collatz}
The \emph{Collatz map} $T\colon\N\to\N$ is
\[
T(n)=
\begin{cases}
n/2, & n \equiv 0 \pmod 2,\\
3n+1, & n \equiv 1 \pmod 2.
\end{cases}
\]
\end{definition}
The Collatz map is known to be deterministic. We say $u$ is a \emph{predecessor} of $x$ if $T(u) = x$. Any natural number can have at most 2 predecessors, one being even and the other being odd. For $u\in\N$ write $\orb(u)$ for the set of numbers in the sequence $\bigl(T^{i}(u)\bigr)_{i\ge0}$, and say that $x$
\emph{occurs at position} $i$ if $T^{i}(u)=x$. 

We say $u$ belongs to a \emph{cycle} if, for some $i \in \mathbb{N}$ and $ i > 0$, $T^{i}(u)=u$. Consequently, all cycles must be finite. We say a value $k$ \emph{enters a cycle} if $k$ does not belong to a cycle but $\orb(k)$ contains an element that is part of a cycle. If a number $n$ never enters a cycle and is not part of a cycle, it belongs to a \emph{divergent trajectory}.

Due to the deterministic nature of the Collatz map, all numbers either belong to a cycle, enter a cycle, or belong to a divergent trajectory \cite{lagarias85}. Currently, the only known positive integer cycle is the \emph{trivial cycle} containing the elements $\{4,2,1\}$, and no divergent trajectories are known to exist. The Collatz Conjecture asserts that all positive integers either belong to this cycle or enter it. For this reason, if one discovered a positive integer nontrivial cycle or divergent trajectory, they would disprove the conjecture.

\begin{remark}
Our results are unconditional on the Collatz Conjecture, hence they are compatible with the existence or nonexistence of both nontrivial cycles and divergent trajectories. The particularly troublesome case is the existence of a nontrivial cycle. We often use dynamical facts about the map to work around this in our proofs.
\end{remark}

\begin{remark}
In Collatz literature, it is common for mathematicians to consider the \emph{accelerated} Collatz map, in which the odd $3n+1$ step is instead $(3n+1)/2$. This does not change any of the dynamics of the traditional map, it is simply convenient shorthand. In this paper, we use the unaccelerated Collatz map for all our proofs, though the results would remain unchanged even if we used its accelerated counterpart.

\end{remark}

\subsection{Reachability and the Structure Under Study}
\label{sec:reachability}

\begin{definition}[Collatz reachability relation]
\label{def:reach}
The binary relation $R \subseteq \N^2$ describes reachability over the Collatz map $T$. If $y \in \orb(x)$, then $y$ is \emph{reachable} from $x$, and $R(x,y)$ is true:
\[
R(x,y)\quad:\Longleftrightarrow\quad \exists i\in\N \quad \bigl(T^{i}(x)=y\bigr).
\]
The relation is reflexive because $R(x,x)$ holds for all $x$, and transitive because $R(x,y) \wedge R(y,z) \implies R(x,z)$.
\end{definition}

In this paper, we analyze the first-order structure
\[
\mathfrak{R}=\bigl(\N;\, 0,\, 1,\, +,\, \le,\, R\bigr),
\]
over the language
\[
\Lang = \{0, 1, +, \le, R\}.
\]

In model theory, a \emph{language} $\Lang$ is a collection of non-logical symbols, each belonging to one of three categories:
\begin{enumerate}[label=(\roman*),leftmargin=*,itemsep=0pt,topsep=2pt]
  \item \textbf{Constant symbols} representing fixed domain elements (here, $0$ and $1$);
  \item \textbf{Function symbols} representing operations mapping tuples to domain elements (here, addition $+$);
  \item \textbf{Relation symbols} representing predicates on tuples (here, binary order $\le$ and reachability $R$).
\end{enumerate}
By themselves, the symbols of a language do not have any meaning. A \emph{structure} $\mathfrak{M}$ over $\Lang$ pairs a domain (here, the natural numbers $\N$) together with mathematical interpretations for every symbol in $\Lang$. In our case, $\mathfrak{R}$ assigns the symbols $0$ and $1$ to the numbers $0$ and $1$, $+$ to integer addition, $\leq$ to integer ordering, and $R$ to Collatz reachability.

\begin{remark}[Terms and constant multiplication]
\label{conv:terms}
Since addition ($+$) is present in $\Lang$ and $1$ is a constant symbol, every number $c \in \N$ and every constant multiple of a variable (such as $3x = x+x+x$) is a valid \emph{term} of $\Lang$. However, variable-by-variable multiplication (such as $x \cdot y$) is not a term of $\Lang$, because the binary multiplication symbol $\times$ is not in $\Lang$. Throughout this paper, we write repeated addition as multiplication by constants, for example $2x$ instead of $x+x$, to improve legibility.
\end{remark}

\subsection{First-order Statements}
\label{sec:fol}

A \emph{first-order formula} of $\Lang$ is built from atomic formulas ($s=t$, $s\le t$, and $R(s,t)$, where $s, t$ are terms) using logical connectives $(\neg, \wedge, \vee, \to)$ and quantifiers $(\exists x, \forall x)$ ranging strictly over individual natural numbers in $\N$. 

A formula with no free variables is called a \emph{sentence}; every sentence $\varphi$ has a definite truth value (`True' or `False') inside $\mathfrak{R}$. For instance, the Collatz Conjecture is expressed as the single $\Lang$-sentence
\[
C \quad:\Longleftrightarrow\quad \forall x \;\bigl(x \ge 1 \longrightarrow R(x,1)\bigr).
\]
\subsection{Decidable Theories and Formal Systems}
\label{sec:decidable}

\begin{definition}[Theory; Decidability]
\label{def:decidable}
The \emph{theory} of a structure $\mathfrak{M}$, written $\Th(\mathfrak{M})$, is the set of all first-order sentences true in $\mathfrak{M}$. A theory is \emph{decidable} if, for any sentence of its language, there exists an algorithm that can correctly determine whether the sentence belongs to the theory. This algorithm must run in finite time. If any of these conditions are not met, the theory is undecidable.

Presburger arithmetic, the theory $\Th(\N; 0, 1, +, \le)$, is decidable \cite{presburger91}. On the other hand, True Arithmetic, $\operatorname{TA} = \Th(\N; 0, 1, +, \times, \le)$, is undecidable \cite{kleene52}. 
\end{definition}

\begin{definition}[Formal system, soundness, effective axiomatization]
\label{def:formalsystem}
A \emph{formal system} (or \emph{formal theory}) $S$ in a language $\mathcal{L}$ consists of a set of axioms and deduction rules used to write mathematical proofs ($S \vdash \varphi$).
\begin{itemize}[leftmargin=*,itemsep=1pt,topsep=2pt]
  \item $S$ is \emph{effectively axiomatized} if its set of axioms can be decided by an algorithm. This ensures that any proposed mathematical proof in $S$ can be mechanically verified. 
\item \(S\) is \emph{sound} if every statement provable in \(S\) is logically valid.
\end{itemize}

\end{definition}

Due to these properties, (ability to verify all proofs, ability to only prove logically valid statements) most standard systems in modern mathematics are sound and effectively axiomatized. Mathematicians investigating the Collatz map and conjecture do so in sound, effectively-axiomatized systems; key examples being Peano Arithmetic and ZFC.

\begin{remark}
It is important to note that Peano Arithmetic and ZFC are \emph{assumed} to be sound. However, this assumption is standard in all of modern mathematics. Ultimately, the fact that soundness is an assumption in PA and ZFC does not majorly affect the significance or applicability of our results.
\end{remark}

\paragraph{The connection between undecidability and provability.}
The term ``undecidable'' connects two concepts in mathematical logic:
\begin{enumerate}[label=(\arabic*),leftmargin=*,itemsep=0pt,topsep=2pt]
  \item \textbf{Algorithmic Undecidability (Turing):} A theory is undecidable if no single algorithm can decide the truth of all its sentences.
  \item \textbf{Unprovability/Independence (G\"odel):} A single sentence $\varphi$ is \emph{independent} (or unprovable) in a formal system $S$ if $S \nvdash \varphi$ and $S \nvdash \neg \varphi$.
\end{enumerate}
The undecidability of a complete theory implies that no sound effectively axiomatized system can prove all sentences in that theory; So, if a theory is undecidable there exist independent sentences in the language of that theory.  This fundamental connection between undecidability and unprovability is a standard theorem in mathematical logic (see Kleene \cite{kleene52}). We provide an outline of the proof below.

Assume for the sake of contradiction that every sentence in an undecidable theory $\Th(\mathfrak{R})$ was provable in a sound, effectively axiomatized system $S$. Then, enumerating the proofs of $S$ results in a decision procedure for $\Th(\mathfrak{R})$, meaning it is \emph{not} undecidable, a contradiction. Therefore, if a theory is undecidable, there exist true statements in its language that sound effectively axiomatized systems can neither prove nor disprove.

\begin{remark}
    Due to the connection between \emph{undecidability} and \emph{independence}, it is common for mathematicians to say "undecidable" when the technically correct term is "independent". For example, when mathematicians attempt to prove the Collatz Conjecture "undecidable" what they usually mean is prove it independent of a sound, effectively axiomatized system.
\end{remark}
\begin{remark}[Theory-level undecidability and the Collatz Conjecture]
\label{rem:theory_vs_sentence}
It is important to note that the undecidability of a theory simply guarantees the \emph{existence} of independent sentences. It does not prove that \emph{every} sentence in the theory is independent. Consequently, our result does not prove the Collatz Conjecture to be independent of systems like ZFC, since it is just one sentence in $\mathfrak{R}$. However, a theory-level undecidability result opens a variety of approaches to settle the question of Collatz decidability. These are explained in Section~\ref{sec:future} (Future Work).
\end{remark}

\subsection{Turing Equivalence}
\begin{definition}[Turing reducibility and Turing equivalence]
\label{def:turing}
Let $A$ and $B$ be decision problems (viewed as sets of sentences).
\begin{itemize}[leftmargin=*,itemsep=1pt,topsep=2pt]
  \item We say $A$ is \emph{Turing-reducible} to $B$, written $A \le_T B$, if an algorithm that can decide the truth of sentences in $B$ can do so for every sentence in $A$.
  \item If $A \le_T B$ and $B \le_T A$, then $A$ and $B$ are \emph{Turing-equivalent} ($A \equiv_T B$).
\end{itemize}
\end{definition}

If a known undecidable theory $\Th(U)$ is Turing-equivalent to a theory $\Th(F)$, then $\Th(F)$ must be undecidable. That is why proving the Turing-equivalence of True Arithmetic (which is a known undecidable theory) and $\Th(\mathfrak{R})$ is a keystone for our results.

\subsection{Definability and the Role of Multiplication}
\label{sec:definability}

\begin{definition}[Definability]
\label{def:definable}
A relation $Q \subseteq \N^k$ is \emph{definable} in a structure $\mathfrak{M}$ if there exists an $\Lang$-formula $\varphi(x_1,\dots,x_k)$ such that $Q = \{(a_1,\dots,a_k) \in \N^k : \mathfrak{M} \models \varphi(a_1,\dots,a_k)\}$.
\end{definition}

For example, in $\mathfrak{R}$, the set of even numbers is definable using addition via the formula $\varphi_{\mathrm{Even}}(x) \iff \exists y \, (x = 2y)$.

Definability of multiplication is the central goal of this paper because it allows us to prove that $\Th(\mathfrak{R}) \equiv_T \operatorname{TA}$:

\subsection{The B\'es Theorem}
\label{sec:bes}
Our proofs are largely self-contained, but they require a key external theorem, namely B\'es' Theorem.

\begin{theorem}[B\`es \cite{bes97}]
\label{thm:bes}
Let $k,\ell\ge2$ be multiplicatively independent integers. If $L\subseteq\N^n$ is $\ell$-recognizable but not definable in Presburger arithmetic $(\N,+)$, then the structure $(\N,+,V_k,L)$ defines the multiplication relation $x \cdot y = z$. 
\end{theorem}

For an integer $k \ge 2$, a set $L \subseteq \N^n$ is \emph{$k$-recognizable} if the set of base-$k$ representations of its elements forms a regular language accepted by a finite automaton. $V_k(x)$ is the largest power of $k$ dividing $x$ for $x \ge 1$ (and $V_k(0)=1$).  For example, $V_2(12) = 4$.

Bès's Theorem establishes that the structure $(\mathbb{N}, +, V_2, 3^{\mathbb{N}})$ defines multiplication (2 and 3 are multiplicatively independent, $3^{\mathbb{N}}$ is $3$-recognizable but not definable in Presburger Arithmetic). In this paper, we demonstrate that our structure $\mathfrak{R} = (\mathbb{N}, +, R)$ can define both the 2-adic valuation $V_2$ and the set of powers of 3, $3^{\mathbb{N}}$. Therefore, $\mathfrak{R}$ is at least as expressive as $(\mathbb{N}, +, V_2, 3^{\mathbb{N}})$. This means that any first-order formula in $(\mathbb{N}, +, V_2, 3^{\mathbb{N}})$ can be  translated into a sentence of $\mathfrak{R}$ by substituting the relations for $V_2$ and $3^{\mathbb{N}}$ with our constructed formulas. It follows directly that $\mathfrak{R}$ defines multiplication.

\paragraph{Defining functions via relations.} In first-order logic, formulas can only evaluate to true or false. For this reason, a function $f(x)$ is \emph{definable} if there exists a formula $K(a,b)$ such that $K$ is true if and only if $b = f(a)$. In the coming proofs, we define the 2-adic valuation by constructing a formula $\Powtwo(x,p)$ in $\mathfrak{R}$, which evaluates to true if and only if $p = V_2(x)$. 

\subsection{Presburger Definability and the Powers of 3}
\label{sec:presburger_def}

 Before applying B\'es' Theorem(Theorem \ref{thm:bes}), we must prove that the set of powers of $3$ is \emph{not definable in Presburger Arithmetic}. The Ginsburg-Spanier Theorem characterizes the sets that are definable in Presburger Arithmetic.

\begin{theorem}[Ginsburg--Spanier Theorem \cite{gs66}]
\label{thm:gs}
A set of $n$-tuples of non-negative integers is definable in Presburger arithmetic if and only if it is a semilinear set.
\end{theorem}

A semilinear set is a finite union of linear sets. As a result, in one dimension ($n=1$), a semilinear set is ultimately periodic. This fact is used in Section~\ref{sec:main}, when B\'es' Theorem is invoked.

\subsection{The MRDP Theorem and Backward Reduction}
\label{sec:backward_reduction}
To prove the Turing Equivalence of $\mathfrak{R}$ and $\operatorname{TA}$, we must first prove $\Th(\mathfrak{R}) \le_T \operatorname{TA}$. This requires demonstrating that Collatz reachability $R(x,y)$ is first-order definable in True Arithmetic. This is done in Section~\ref{sec:main}, when we invoke the MRDP Theorem.

\begin{theorem}[MRDP Theorem \cite{matiyasevich03}]
\label{thm:mrdp}
``Every recursively enumerable set is Diophantine.''
\end{theorem}

A set $Q \subseteq \N^k$ is \emph{recursively enumerable} if there exists a deterministic algorithm that halts and accepts input $\mathbf{x}$ if and only if $\mathbf{x} \in Q$. It is important to note that for inputs $\mathbf{x} \notin Q$, the algorithm is not required to halt.

Recall that the Collatz Reachability relation is a set $R \subseteq \N^2$. This set is recursively enumerable because the Collatz Map solely contains computable arithmetic operations. As a result, a deterministic algorithm can compute $T^i(x)$ for $i = 0, 1, 2, \dots$ and halt upon encountering $y$. If $y \in \orb(x)$, the algorithm confirms reachability in finite time; if $y \notin \orb(x)$, the algorithm will run indefinitely.

Because Diophantine sets are definable in $\operatorname{TA}$ (the language of $\operatorname{TA}$ contains addition, multiplication, and existential quantifiers), the MRDP Theorem proves that $R(x,y)$ is definable in $\operatorname{TA}$.

\subsection{Quantifier Fragments and Bounded Formulas}
\label{sec:bounded}

In mathematical logic, \emph{quantifier fragments} provide a way to measure the complexity of formulas in a language $\Lang$. Formulas are classified into a hierarchy ($\Delta_0, \Sigma_1, \Pi_1, \Sigma_2, \Pi_2, \dots$) based on the number of alternating blocks of unbounded quantifiers ($\exists$ and $\forall$) they contain. If a restricted sub-fragment of a language (such as the $\Pi_1$ fragment) is undecidable, then every larger fragment containing it is provably undecidable as well.

The classification of quantifier fragments is not required to understand the main results and proofs in Sections 4--8. They are important in Section \ref{sec:future} (Future Work), where we discuss pinpointing the minimal fragment of $\Lang$ that contains the Collatz sentence.
\section{Proof Overview}
\label{sec:overview}

The ultimate goal of our proof is to establish that $\Th(\mathfrak{R}) \equiv_T \operatorname{TA}$ by demonstrating that multiplication is first-order definable in $\mathfrak{R}$. We first prove that $\mathfrak{R}$ defines the $2$-adic valuation function, then we prove it defines the powers of $3$. Using these constructions, we apply B\'es' theorem and prove the Turing equivalence of $\mathfrak{R}$ and True Arithmetic.

In section 4, we establish the elementary formulas used throughout our proofs. In section 5, we establish key properties about Collatz cycles used in our proofs. Section 6 contains the proof that the 2-adic valuation is definable in $\mathfrak{R}$. Section 7 contains the proof for the powers of 3. In section 8 we combine both of these constructions to apply Bes' theorem and prove Turing equivalence.

\section{Elementary Formulas}
\label{sec:elementary}
The constructions throughout the paper make frequent use of the below formulas, hence we refer to them as \emph{elementary formulas}. 

\begin{definition}
\label{def:elementary}
\begin{align}
IsEven(y)&\equiv\exists s\ (y=2s),\\
IsOdd(y)&\equiv\exists s\ (y=2s+1),\\
\Step(x,z)&\equiv\bigl(IsEven(x)\wedge x=2z\bigr)\vee\bigl(IsOdd(x)\wedge z=3x+1\bigr),\\
\Transient(t)&\equiv\exists z\ \bigl(\Step(t,z)\wedge\neg R(z,t)\bigr).
\end{align}
\end{definition}

The formula $\Step$ defines the graph of $T$ (the Collatz map); it holds when $z$ directly follows $x$ in $T$. $\Transient$
holds when the orbit of $t$ never returns to $t$, in other words when $t$ does not belong to a cycle.

\begin{lemma}[Correctness of $\Step$ and $\Transient$]
\label{lem:step}
For all $x,z,t\in\N$:
\begin{enumerate}[label=(\roman*),nosep]
\item $\mathfrak{R}\models\Step(x,z)$ iff $z=T(x)$;
\item $\mathfrak{R}\models\Transient(t)$ iff $t$ does not lie on a cycle of $T$.
\end{enumerate}
\end{lemma}

\begin{proof}
(i) Since $IsEven(x)$ and $IsOdd(x)$ are mutually exclusive, the two disjuncts of $Step$ are exclusive. If $x$ is even, the first disjunct holds exactly when $x=2z$, i.e., $z=x/2=T(x)$. If $x$ is odd, the second holds exactly when $z=3x+1=T(x)$. 

(ii) Because the Collatz map is deterministic, $t$ lies on a cycle if and only if $T(t)$ returns to $t$, written as $R(T(t),t)$. By (i) the
witness $z$ in $\Transient$ is forced to equal $T(t)$, so $\Transient(t)$ states $\neg R(T(t),t)$, which is only true when $t$ does not lie on a cycle. 
\end{proof}

\section{Cycle Properties}
\label{sec:cycles}
As stated earlier, since our proofs do not assume the truth of the  Collatz Conjecture, we must account for the existence of nontrivial cycles. In this section, we prove the crucial properties about cycles utilized in subsequent constructions.
         
\begin{lemma}[Unique Cycle Predecessor]
\label{lem:unique-pred}
If $y$ lies on a cycle, then $y$ has exactly one predecessor in $\mathbb{N}$ that belongs to a cycle.
\end{lemma}

\begin{proof}
Let $y$ belong to a cycle, and let $C$ denote the set of all numbers in this cycle. By the definition of a cycle, for any member $u$ in $C$, $T(u) \in C$. This means that $T$ maps $C$ surjectively onto itself ($T(C) = C$)

By definition, $C$ is a finite set. Since any surjective map from a finite set to itself is a bijection, $y$ has a unique predecessor in $C$. 

This proves that $y$ has exactly one predecessor belonging to $C$, but it does not yet prove that it has exactly one predecessor belonging to a cycle. There is a possibility that it has a predecessor belonging to a different cycle.

Assume for the sake of contradiction that the second predecessor, $b$, belongs to a \emph{different} cycle, denote the set containing its members as $C'$. In other words, $T(b) = y$, $b \in C'$, and $b \notin C$. 

Since $b$ is in a cycle, $b \in \orb(T(b))$.
Since $T(b) = y$, $\orb(T(b)) = \orb(y) = C$. Therefore, $b \in C$, contradicting the initial assumption.

Ultimately, we have shown that $y$ has exactly one predecessor belonging to $C$, and no predecessors belonging to a cycle whose elements are not contained in $C$. Therefore, if $y$ lies on a cycle, then $y$ has exactly one predecessor in $\mathbb{N}$ that belongs to a cycle.
\end{proof}

The following two lemmas serve to prove that positive multiples of $3$ cannot belong to Collatz Cycles.

\begin{lemma}[No multiple of $3$ has an odd
predecessor.]
\label{lem:A}

\begin{proof}
Assume for the sake of contradiction that there exists a multiple of $3$ with an odd predecessor. This implies that there exists $k \in \mathbb{N}$ such that $3k+1$ is a multiple of $3$. So, $3k+1 \equiv 0 \pmod{3}$, which is contradictory.
\end{proof}
\end{lemma}

\begin{lemma}[No positive multiple of $3$ lies on a cycle of $T$]
\label{lem:B}
If $n\equiv0\pmod3$ and $n\ge1$, then $n$ does not belong to a cycle.
\end{lemma}

\begin{proof}
Assume for the sake of contradiction that $n$ belongs to a cycle, let $C$ denote the set of its members. By lemma \ref{lem:unique-pred} every element of a cycle has exactly one predecessor that is in the same cycle. The only possible predecessors of $n$ are $2n$ (even branch) and $(n-1)/3$ (odd branch).

Since $n$ is a multiple of 3, it cannot have an odd predecessor, this was shown in Lemma~\ref{lem:A}. Therefore, the predecessor of $n$ must be $2n$, implying $2n\in C$.

Since $n$ is a multiple of $3$, $2n$ is as well. Using the same argument for $2n$, $4n\in C$, and by induction $2^jn\in C$ for every $j\ge0$. 

Because $n \ge 1$, each of these terms are distinct, implying that $C$ contains infinitely many elements. This contradicts the property that cycles must have a finite number of elements.
\end{proof}

\section{Defining the $2$-adic Valuation in $\mathfrak{R}$}
\label{sec:val2part}

\begin{definition}
The 2-adic valuation of an integer $x \ge 1$, denoted as $V_2(x)$, is the highest power of 2 that divides $x$, with the special case defined as $V_2(0) = 1$. Formally, for $x \ge 1$, it is defined as:
$$V_2(x) = \max \{ 2^k : k \in \mathbb{N} \text{ and } 2^k \mid x \}$$
For example, since the highest power of 2 dividing 12 is $4$, we have $V_2(12) = 4$.
\end{definition}

In this section, we define the $2$-adic valuation in $\mathfrak{R}$. We do so by constructing a predicate $\Valtwo(x,p)$ such that $\mathfrak{R}\models\Valtwo(x,p)\quad\Longleftrightarrow\quad p=V_2(x)$. To construct this predicate, we proceed in three steps: first, we isolate the first odd number within a Collatz trajectory (section \ref{sec:oddcore}); second, we use this to define the set of powers of 2 (Section \ref{sec:pow2}); and finally, we use these constructions combined with an arithmetic property to construct the complete graph of $V_2(x)$ (Section \ref{sec:val2}).

\subsection{The Odd Core}
\label{sec:oddcore}
In this section, we create a predicate in $\mathfrak{R}$ that can extract the \emph{odd part} of a number.
\begin{definition} [Odd part function]
$\op\colon\N\to\N$, $\op(x)=x/V_2(x)$, informally called the \emph{odd part} of $x$. For example, $\op(12) = 12/4 = 3$
\end{definition}

We now introduce the OddCore formula, meant to partially define the graph of $\op(x)$ in $\mathfrak{R}$. Informally, we use the idea that the first odd number in the trajectory of any number $x$ will be its odd part. This is because the Collatz map will continuously divide $x$ by 2 until it reaches its odd part. For example, the trajectory of $12$: $12$, $6$, $3$, $...$ Here, $3$ is the first odd number in its trajectory and $3$ is also the odd part of $12$. 

\begin{definition}
\label{def:oddcore}
\[
\OddCore(x,y)\equiv\ IsOdd(y)\wedge R(x,y)\wedge
\forall z\ \bigl((R(x,z)\wedge R(z,y)\wedge z\ne y)\to IsEven(z)\bigr).
\]
\end{definition}

OddCore($x,y$) holds when $y$ is odd, reachable from $x$, and for any number $z$ on the path from $x$ to $y$, $z$ must be even. In other words, assuming $y$ does not belong to a cycle, OddCore($x,y$) holds when $y$ is the \emph{first} odd number on the orbit of $x$. This allows us to partially define $\op(x)$

\paragraph{Why $y$ belonging to a cycle breaks OddCore.} Informally, OddCore functions by checking the numbers "between" $x$ and $y$. If every such number is even, there are no odd numbers between $x$ and $y$; meaning that, since $y$ is odd, it must be the first odd number in $x$'s trajectory. Here, "between" means all numbers in $\orb(x)$ but not in $\orb(y)$. The predicate identifies all the "between" numbers through this conjunct: $\forall z\ \bigl((R(x,z)\wedge R(z,y)\wedge z\ne y)$.

If $y$ belonged to a cycle, then for any $k \in \orb(y)$, $R(k,y)$ holds. Since $R(x,k)$ holds (if $k$ is reachable from $y$ then it must be reachable from $x$), $k$ would satisfy the conjunct. This means that, if $y$ was on a cycle, OddCore would check numbers that belong to $\orb(y)$, or come "after" $y$. Regardless of whether all the numbers "between" $x$ and $y$ were even, the predicate would also check that all the numbers after $y$ are even, deeming $y$ as invalid whether or not $y$ truly was the first odd number on $x$'s trajectory.

To circumvent this, we use the fact proven in Lemma~\ref{lem:B}: multiples of 3 cannot belong to cycles. When $x$ is a multiple of $3$, $\op(x)$ is a multiple of $3$; in other words, the first odd number in $x$'s trajectory is a multiple of $3$ and cannot be on a cycle. We now prove that the OddCore predicate can define the graph of $\op(x)$ when $x$ is a multiple of $3$.

\begin{remark}
 This is why earlier we said that OddCore could \emph{partially} define $\op(x)$, since it is only valid when $x$ is divisible by $3$. Though this definition is partial, it is ultimately used to define the \emph{complete} graph of the 2-adic valuation.  
\end{remark}

\begin{lemma}[Odd core of a multiple of three]
\label{lem:oddcore}
Let $x\ge1$ with $3\mid x$, and write $x=2^km$ with $m$ odd. Then
\[
\mathfrak{R}\models\OddCore(x,y)\quad\Longleftrightarrow\quad y=m.
\]
In particular $\OddCore(x,y)$ is true iff $y = \op(x)$.
\end{lemma}

\begin{proof}
The orbit of $x$ opens with $k$ uninterrupted halvings,
\[
x=2^km\to2^{k-1}m\to\cdots\to2m\to m,
\]
Each of $2^km,\dots,2m$ is even, $m$ is the first odd value in the orbit from $x$. We show that $y=m$ satisfies the predicate and that no other $y$ does.

\smallskip
\noindent\emph{Existence.} Take $y=m$. Then $IsOdd(m)$ and $R(x,m)$ hold. Let $z$ satisfy
$R(x,z)$, $R(z,m)$ and $z\ne m$. We now prove via contradiction that $z$ lies in the initial halving segment. 

Assume that $z$ does not lie in the initial segment. $R(x,z)$ holds, meaning that $z \in \orb(x)$. Since $m \in \orb(x)$ and $z \neq m$, the only way $z$ is not in the segment is if it occurs \emph{after} $m$ in the orbit of $x$. Therefore, $z \in \orb(m)$ and there exists $i \in \mathbb{N}$, $i>0$ (since $z \neq m$) such that $T^i(m) = z$. $R(z,m)$ holds by assumption, meaning there exists $h \in \mathbb{N}$, $h>0$ (since $z \neq m$) such that $T^h(z) = m$. By substituting for $z$ we get $T^h(T^i(m)) = m$. Since $h,i > 0$, $m$ must belong to a cycle. But
$3\mid m$, meaning it cannot belong to a cycle as shown in Lemma~\ref{lem:B}, leading to a contradiction. Hence $z\in\{2^km,\dots,2m\}$, and every such $z$
is even. So the universal clause holds and $\OddCore(x,m)$ is satisfied.

\smallskip
\noindent\emph{Uniqueness.} Suppose for contradiction $\OddCore(x,y)$ is true with $y\ne m$. Then $y$ is odd and $R(x,y)$ holds, so
$y \in \orb(x)$; since every entry before $m$ is even and $y$ is odd, $y$ occurs at or after
$m$, and $y\ne m$ forces strictly after. This means that $R(m,y)$ holds. Now instantiate the universal clause at $z:=m$. We have
$R(x,m)$, $R(m,y)$ and $m\ne y$, so the clause requires $IsEven(m)$, which is false. Hence
$\OddCore(x,y)$ fails.
\end{proof}

\subsection{The Powers of $2$}
Using OddCore, we can now define the powers of $2$. 
\label{sec:pow2}

\begin{definition}
\[
\Powtwo(p)\equiv\OddCore(3p,3).
\]
\end{definition}

\begin{proposition}
\label{prop:pow2}
$\mathfrak{R}\models\Powtwo(p)$ if and only if $p=2^k$ for some $k\ge0$.
\end{proposition}

\begin{proof}
If $p\ge1$ then $3p$ is a positive multiple of $3$, so Lemma~\ref{lem:oddcore} applies and
$\OddCore(3p,y)$ holds exactly for $y=\op(3p)=3\op(p)$, the last equality holds because $3$ is odd.
Hence $\Powtwo(p)$ holds iff $3\op(p)=3$, iff $\op(p)=1$. $\op(p)=1$ means that $p = 1*V_2(p) = V_2(p)$. This is true iff $p = 2^k$, $k \geq 0$. The edge case, $p=0$, is also handled. If $p=0$ then $3p=0$ and $R(0,3)$ is false, so $\Powtwo(0)$ fails. 
\end{proof}

\subsection{The $2$-adic Valuation}
With the powers of 2 defined, we now introduce a key arithmetic property and use it to construct the formula that defines the $2$-adic valuation.
\label{sec:val2}

\begin{lemma}[Additive fingerprint]
\label{lem:fingerprint}
Let $x\ge1$ with $x=2^km$, $m$ odd, and let $p=2^j$. Then
\[
\op(x+p)=\op(m+1)\quad\Longleftrightarrow\quad j=k.
\]
In particular, $p$ must equal $V_2(x)$
\end{lemma}

\begin{proof}
We shall prove this bidirectionally, the first direction being  that $j=k$ is valid and the converse being that $j \neq k$ leads to a contradiction. 

($\Leftarrow$) If $j=k$ then $x+p=2^km+2^k=2^k(m+1)$, and since $2^k$ contributes only factors
of $2$, $\op(x+p)=\op(m+1)$.

($\Rightarrow$) Since $m$ is odd, $m+1$ is even, hence
\begin{equation}
\label{eq:half}
\op(m+1)\le\frac{m+1}{2}<m+1.
\end{equation}

Assume for the sake of contradiction that $j \neq k$. This leaves 2 cases, either $j<k$ or $j>k$. We show both cases produce an odd part greater than $m+1$, which by \eqref{eq:half} cannot equal $\op(m+1)$.

\emph{Case $j<k$.} Then $x+2^j= 2^km+ 2^j = 2^j\bigl(2^{k-j}m+1\bigr)$, and $2^{k-j}m+1$ is odd because
$k-j\ge1$. Hence $\op(x+p)=2^{k-j}m+1\ge2m+1>m+1$.

\emph{Case $j>k$.} Then $x+2^j= 2^km+ 2^j = 2^k\bigl(m+2^{j-k}\bigr)$, and $m+2^{j-k}$ is odd because
$j-k\ge1$ and $m$ is odd. Hence $\op(x+p)=m+2^{j-k}\ge m+2>m+1$.

In both cases $\op(x+p)>m+1>\op(m+1)$, so equality fails and $j \neq k$ is false.
\end{proof}

Using this property, we can construct our final 2-adic valuation formula.

\begin{definition}
\label{def:val2}
\[
\Valtwo(x,p)\equiv
\bigl(x=0\wedge p=1\bigr)\vee
\Bigl[\Powtwo(p)\wedge
\exists M\ \exists M'\;
\begin{aligned}[t]
\bigl(&\OddCore(3x,M)\\
&\wedge\OddCore(M+3,M')\\
&\wedge\OddCore(3x+3p,M')\bigr)\Bigr].
\end{aligned}
\]
\end{definition}

The three calls to $\OddCore$ read off the odd parts of $3x$, of $3(m+1)$, and of $3(x+p)$; the
formula holds exactly when the last two are equal, which by Lemma~\ref{lem:fingerprint} singles out $p=\vtwo(x)$. The factors of $3$ are present to ensure that OddCore is always called on a multiple of $3$, meaning Lemma~\ref{lem:oddcore} applies.

\begin{remark}[Why the $x=0$ disjunct is present]
\label{rem:zero}
 When B\'es proved Theorem~\ref{thm:bes}, he defined $V_k$ as the function that
\emph{maps $0$ to $1$} and maps $x\ge1$ to the largest power of $k$ dividing $x$. Without the
first disjunct our formula would be false at $x=0$ for every $p$: since $0$ only maps to itself, $M$ would be $0$, and $\OddCore(0,0)$ requires $IsOdd(0)$, which fails. The resulting relation would be
\emph{partial}, not allowing us to apply his theorem.
\end{remark}

\begin{proposition}[Correctness of $\Valtwo$]
\label{prop:val2}
For every $x,p\in\N$,
\[
\mathfrak{R}\models\Valtwo(x,p)\quad\Longleftrightarrow\quad p=V_2(x),
\]
where $V_2(0)=1$ and $V_2(x)=2^{\vtwo(x)}$ for $x\ge1$.
\end{proposition}

\begin{proof}
For $x=0$ the second disjunct is false, as noted in Remark~\ref{rem:zero}, and the first holds
exactly for $p=1=V_2(0)$. So, when $x = 0$ the formula is correct. Suppose henceforth $x\ge1$ and write $x=2^km$ with $m$ odd. This means that the first disjunct is false, we now consider the second. By Proposition~\ref{prop:pow2} the conjunct $\Powtwo(p)$ restricts $p$ to be a
power of two, say $p=2^j$.

Each of the three $\OddCore$ calls is made at a positive multiple of $3$: the arguments are $3x$,
$M+3$, and $3x+3p=3(x+p)$, and the middle one is a multiple of $3$ once we know $3\mid M$, which
the first call demonstrates. So Lemma~\ref{lem:oddcore} applies to each call:
\begin{align*}
\OddCore(3x,M)&\iff M=\op(3x)=3\op(x)=3m,\\
\OddCore(M+3,M')&\iff M'=\op(3m+3)=\op\bigl(3(m+1)\bigr)=3\op(m+1),\\
\OddCore(3x+3p,M')&\iff M'=\op\bigl(3(x+p)\bigr)=3\op(x+p).
\end{align*}
The second and third lines force $3\op(m+1)=3\op(x+p)$, i.e., $\op(x+p)=\op(m+1)$. By
Lemma~\ref{lem:fingerprint} this holds iff $j=k$, i.e., iff $p=V_2(x)$.
\end{proof}

\section{Defining the Powers of $3$}
\label{sec:p3}

In this section, we define the powers of $3$ in $\mathfrak{R}$. We do so by constructing a formula $\Pthree(y)$ such that $\mathfrak{R}\models\Pthree(y)\quad\Longleftrightarrow\quad y \in 3^\N$. To construct this formula, we proceed in three steps: First, we introduce a dynamical identity of the Collatz Map involving the powers of $3$; second, we construct a formula that defines select powers of $3$ based on this identity; finally, we use a forced transience property and construct a formula that defines the complete powers of $3$.

\subsection{The Base-Change Identity and the Seed}

 In this section, we prove that any number of the form $2^m-1$ will reach $3^m-1$ through iteration of the Collatz map. We then construct a formula that defines numbers of the form $2^m-1$, using the power of $2$ formula in Section ~\ref{sec:pow2}. Explained informally, to define the powers of $3$ we will construct a formula that can identify when the $2^m-1$ orbit reaches $3^m-1$; this section is the setup for that formula.
\begin{lemma}[The base-change identity]
\label{lem:identity}
For every $m\ge1$ and every $0\le i\le m$, write $a_i:=3^i2^{m-i}-1$. Then
$a_0=2^m-1$, $a_m=3^m-1$, and the orbit of $a_0$ under $T$ passes through
\[
a_0\to2a_1\to a_1\to2a_2\to a_2\to\cdots\to2a_m\to a_m,
\]
with $a_i$ occurring at position $2i$ and $2a_i$ at position $2i-1$. Moreover $a_i$ is odd for
$0\le i<m$, and $a_m=3^m-1$ is even. In particular $T^{2m}(2^m-1)=3^m-1$, and
$2(3^m-1)$ occurs on the orbit immediately before $3^m-1$.
\end{lemma}

\begin{proof}
For $0\le i<m$ the number $a_i=3^i2^{m-i}-1$ is odd, since $3^i2^{m-i}$ is even
($m-i\ge1$). Applying the odd branch,
\[
3a_i+1=3^{i+1}2^{m-i}-3+1=3^{i+1}2^{m-i}-2
=2\bigl(3^{i+1}2^{m-i-1}-1\bigr)=2a_{i+1},
\]
which is even; halving gives $a_{i+1}$. Iterating the Collatz map from $i=0$ to $i=m-1$ results in the sequence of $2m$ values displayed above. The final term is
$a_m=3^m2^0-1=3^m-1$, which is even because $3^m$ is odd, and its predecessor is
$2a_m=2(3^m-1)$.
\end{proof}

The base-change identity demonstrates that there is an alternating parity pattern along the trajectory of $2^m-1$. An odd value $a_i$ is followed by an even value $2a_{i+1}$ which is once again followed by an odd value $a_{i+1}$. The alternating pattern breaks at $a_m=3^m-1$, which is even rather than odd. Explained informally, the coming formulas will identify when the alternating parity pattern starting from $2^m-1$ \emph{first} breaks, since this corresponds to the sequence reaching $3^m-1$.

Now, we must create a formula to define our starting point of $2^m-1$. 

\begin{definition}[Seed formula]
\label{def:seed}
\begin{align}
\Seed(u)&\equiv\Powtwo(u+1)
\end{align}
\end{definition}
By proposition \ref{prop:pow2}, $\Seed(u)$ holds exactly when $u=2^m-1$ for some $m\ge0$. 

\subsection{Candidates and the Target Formula}

With our seed established, we proceed by constructing a formula that identifies when the alternating parity pattern breaks. To do so, we introduce the notion of a \emph{candidate}, and create a formula that can define the first candidate in a sequence. We then prove that, starting at $2^m-1$, this formula shall define numbers of the form $3^m-1$.

\begin{definition}[Candidate]
\label{def:candidate}
Let $u\in\N$. Say that $t$ is a \emph{$u$-candidate} if $t$ is even, $R(u,t)$, and $R(u,2t)$.
\end{definition}

\begin{lemma}[Candidates are entered by halving]
\label{lem:cand}
Let $t$ be a $u$-candidate that does not lie on a cycle. Then $t$ occurs exactly once in $\orb(u)$,
at some position $i\ge1$, and $T^{i-1}(u)=2t$. That is, the step into $t$ is a halving.
\end{lemma}

\begin{proof}
First, we establish why $i \ge 1$. If $i=0$ then $t=u$ and $R(u,2t)$ gives $R(t,2t)$; since $T(2t)=t$, $T$ returns to $t$, so $t$ lies on a cycle, which is a contradiction. Since $t$ does not lie on a cycle, $t$ occurs exactly once in $\orb(u)$; say it enters at position $i$. By hypothesis $2t\in\orb(u)$, occurring at
some position $j$. Since $2t$ is even, $T(2t)=t$, so $t$ occurs at position $j+1$. Since $t$ occurs once  in $\orb(u)$, $i=j+1\ge1$, and $T^{i-1}(u)=2t$.
\end{proof}

We now introduce the formula meant to select the first candidate along the trajectory of a given number $u$. A number $t$ will satisfy the below formula if it is a candidate, and if no prior value $z$ is a candidate. 

\begin{definition}[Target formula]
\label{def:target}
\begin{align}
\Target(u,t)&\equiv R(u,t)\wedge\ IsEven(t)\wedge R(u,2t)\notag\\
&\qquad\wedge\forall z\ \bigl((R(u,z)\wedge R(z,t)\wedge z\ne t\wedge\ IsEven(z))
\to\neg R(u,2z)\bigr)
\end{align}
\end{definition}

\begin{lemma}[$\Target$ selects the first candidate]
\label{lem:target-first}
Let $u\in\N$ and let $t$ be such that $\Target(u,t)$ and $\Transient(t)$ both hold. Then $t$ is a
$u$-candidate, and no $u$-candidate occurs before $t$ in $\orb(u)$.

Conversely, if $t$ is a $u$-candidate not lying on a cycle and no $u$-candidate occurs strictly
before $t$ in $\orb(u)$, then $\Target(u,t)$ holds.
\end{lemma}

\begin{proof}
\emph{Forward.} The first three conjuncts of $\Target(u,t)$ say exactly that $t$ is a
$u$-candidate. Since $\Transient(t)$ holds, $t$ does not lie on a cycle.
Suppose some $u$-candidate occurs strictly before $t$, and let $z$ be the last such candidate. Then $z$ does
not lie on a cycle, otherwise $t \in \orb(z)$ would be on that same cycle. Also
$R(u,z)$, $R(z,t)$, $IsEven(z)$, and $z\ne t$ because $t$ occurs exactly once and $z$ occurs at an
earlier position. So the antecedent of the universal clause of $\Target(u,t)$ holds at $z$. This means $z$ must satisfy the clause which requires $\neg R(u,2z)$. But $z$ is a candidate, so $R(u,2z)$. This is a contradiction.

\emph{Converse.} The first three conjuncts hold because $t$ is a candidate. Let $z$ satisfy
$R(u,z)$, $R(z,t)$, $z\ne t$, $IsEven(z)$. Since $t$ does not lie on a cycle, $t$ occurs exactly
once and $z$, reaching $t$ and differing from it, occurs strictly before $t$. By hypothesis $z$ is
not a candidate. Since $z$ is even and on $\orb(u)$, satisfying $2$ of the $3$ requirements to be a candidate, $\neg R(u,2z)$ must hold. So the clause holds.
\end{proof}

\paragraph{Why Target fails when the first candidate belongs to a cycle.} Let $t$ be the first candidate on the trajectory of $u$. Similar to OddCore, Target functions by checking the numbers "between" $u$ and $t$ via the conjunct $\forall z\ \bigl((R(u,z)\wedge R(z,t)\wedge z\ne t$)). As a result, it faces the same issue that OddCore did (explained in section \ref{sec:oddcore}) when $t$ belongs to a cycle: it will check the numbers "after" $t$ rather than solely the numbers between $u$ and $t$. As a result, the predicate may deem $t$ invalid even though it is the first candidate. This is why we have assumed that $\Transient(t)$ holds in the above proof. Later, when constructing the powers of $3$ formula, we will introduce a mechanism that guarantees the first candidate will be transient.

We now prove that along the trajectory of $2^m-1$, $3^m-1$ is the first candidate. Using this proof, we can later apply Target to numbers of the form $2^m-1$ to ultimately define the powers of $3$.

\begin{lemma}[No earlier candidate]
\label{lem:noearlier}
Let $m\ge2$, $u=2^m-1$, $t^*=3^m-1$, and let $a_i$ be as in Lemma~\ref{lem:identity}. Then
for every $1\le i\le m$,
\[
4a_i\in\orb(u)\quad\Longrightarrow\quad t^*\text{ lies on a cycle}.
\]
Consequently, if $t^*$ does not lie on a cycle then no $u$-candidate occurs strictly before $t^*$,
and $t^*$ itself is a $u$-candidate.
\end{lemma}

\begin{proof}
The initial segment of $\orb(u)$ is an explicit finite list, and we first check that $4a_i$ is not
on it; we then show that any later occurrence of $4a_i$ would force a value already seen to occur
twice, hence a cycle through $t^*$; finally we read off the candidates.

\emph{Step 1: $4a_i$ does not occur in the initial segment.} By Lemma~\ref{lem:identity}, the
initial segment is
\[
a_0,\ 2a_1,\ a_1,\ \dots,\ 2a_m,\ a_m.
\]
The value $4a_i$ is even, while $a_0,\dots,a_{m-1}$ are odd, so the only candidates for
coincidence are $4a_i=a_m$ and $4a_i=2a_j$ for some $1\le j\le m$.

If $4a_i=a_m$ then $4(3^i2^{m-i}-1)=3^m-1$, i.e.,
\[
3^i2^{m-i+2}=3^m+3=3(3^{m-1}+1).
\]
For $m\ge2$ we have $3^{m-1}+1\equiv1\pmod3$, so the right side is divisible by $3$ exactly
once; hence $i=1$, giving $2^{m+1}=3^{m-1}+1$. For $m=2,3,4$ this reads $8=4$, $16=10$,
$32=28$, all false, and for $m\ge5$ one has $3^{m-1}+1>2^{m+1}$ by induction. So this case is
impossible.

If $4a_i=2a_j$ then $2a_i=a_j$, which is even, so $j=m$ and
$2(3^i2^{m-i}-1)=3^m-1$, i.e., $3^i2^{m-i+1}=3^m+1$. The right side is
$\equiv1\pmod3$ for $m\ge1$ while the left is divisible by $3$ since $i\ge1$. This case is also impossible.

\emph{Step 2.} Suppose $4a_i\in\orb(u)$. By Step 1 it occurs at a position $>2m$, that is,
strictly after $a_m=t^*$. Then $2a_i=T(4a_i)$ also occurs at a position $>2m$. But
Lemma~\ref{lem:identity} places $2a_i$ at position $2i-1\le2m-1<2m$. So $2a_i$ occurs at two
distinct positions, hence lies on a cycle. That cycle contains every
value occurring between the two occurrences, in particular $t^*$, which occurs at position $2m$.

\emph{Step 3.} Assume $t^*$ does not lie on a cycle. Let $z$ be a $u$-candidate occurring strictly
before $t^*$. Then $z$ is even and occurs in the initial segment at a position $<2m$, so by
Lemma~\ref{lem:identity} and the parity of the $a_j$ we get $z=2a_i$ for some $1\le i\le m$.
Being a candidate, $R(u,2z)=R(u,4a_i)$ holds, so by Step 2 $t^*$ lies on a cycle, a contradiction.
Finally $t^*$ is itself a $u$-candidate: it is even, $R(u,t^*)$ holds, and $R(u,2t^*)$ holds because
$2a_m$ occurs at position $2m-1$.
\end{proof}

\subsection{Defining the Powers of Three}

Because the behavior of $\Target$ can be corrupted by cycles, we define an intermediate formula $\Ee$ intended to safely define $y=3^m$ only for those $m$ whose target $3^m-1$ is guaranteed to be transient (acyclic). After this, we prove that there are infinite values of $m$ such that $3^m-1$ is transient and we use this fact to define the powers of $3$.

\begin{definition}[Transient extraction formula]
\label{def:E}
\begin{align}
\Ee(y)&\equiv\exists u \exists t\;
\bigl(\Seed(u)\wedge\Target(u,t)\wedge\Transient(t)\wedge y=t+1\bigr)
\end{align}
\end{definition}

\begin{proposition}[Proof of $\Ee$]
\label{prop:E}
For every $y\in\N$,
\[
\mathfrak{R}\models\Ee(y)\quad\Longleftrightarrow\quad
y=3^m\text{ for some }m\ge2\text{ such that }3^m-1\text{ does not lie on a cycle}.
\]
\end{proposition}

\begin{proof}
($\Leftarrow$) (If $y = 3^m$ and $3^m-1$ does not belong to a cycle, $E(y)$ holds.) Let $m\ge2$ with $t^*=3^m-1$ not on a cycle, and set $u=2^m-1$, $y=3^m$.
Then $\Seed(u)$ holds, since $u+1=2^m$. By
Lemma~\ref{lem:noearlier}, $t^*$ is a $u$-candidate and no candidate precedes it, so by the
converse half of Lemma~\ref{lem:target-first}, $\Target(u,t^*)$ holds. $\Transient(t^*)$ holds
by definition. Finally, $y=t^*+1 = 3^m$ holds.

($\Rightarrow$) (If  $E(y)$ holds then $y = 3^m$ and $3^m-1$ does not belong to a cycle.) Suppose $\Ee(y)$, witnessed by $u,t$. By 
$\Seed(u)\equiv\Powtwo(u+1)$ we have $u=2^m-1$ for some $m\ge0$. $t$ does not lie on a cycle. Additionally, for $\Target(u,t)$to hold, $t$ must be the first $u$-candidate.

If $m=0$ then $u=0$ and $\orb(0)=(0,0,\dots)$, so $t=0$, which lies on a cycle; so this case is excluded. If
$m=1$ then $u=1$ and $\orb(1)=(1,4,2,1,\dots)$, all of whose members lie on the cycle
$\{1,4,2\}$; again this case is excluded. So $m\ge2$.

By the forward half of Lemma~\ref{lem:target-first}, $t$ is a $u$-candidate and no $u$-candidate occurs strictly before $t$. Now, we must first prove that, if $E(y)$ holds, $3^m-1$ cannot be cyclic, then use Lemma ~\ref{lem:noearlier} to prove that $t = 3^m-1$.

Assume for the sake of contradiction that $3^m-1$ belongs to a cycle. Since $3^m-1$ occurs at position $2m$ of $\orb(u)$, every value occurring after position $2m$ would also be cyclic. Since $t$ must be acyclic (due to the transience condition), it would have to occur
at a position $\le2m$. Each $2a_i$ for $1\le i\le m$ is entered in the initial segment via an odd step
$a_{i-1}\to2a_i$, since $3a_{i-1}+1=2a_i$ by Lemma~\ref{lem:identity}. 
By Lemma~\ref{lem:cand}, a transient candidate must be entered by halving, so $t$
cannot be any $2a_i$; hence $t=t^*=3^m-1$. But $\Transient(t)$ then contradicts
the assumption that $3^m-1$ lies on a cycle.

Then, by Lemma~\ref{lem:noearlier}, $t = 3^m-1$ is then the first $u$-candidate. Therefore $y=t+1=3^m$ with $3^m-1$ not on a cycle.
\end{proof}

Now, we prove a forced transience property involving numbers of the form $3^m-1$.

\begin{lemma}[Forced transience]
\label{lem:forced}
Let $m\ge2$ be even. Then at least one of $3^m-1$ and $3^{m-1}-1$ does not belong to a cycle.
\end{lemma}

\begin{proof}
Let
\[
z=\frac{3^m-1}{2},\qquad b=\frac{3^{m-1}-1}{2}.
\]
Since $3^j-1$ is even for every $j\ge1$, both $z$ and $b$ are integers. We now prove $2$ facts about $z$ and $b$.

\emph{(1) $2z=3^m-1$ and $T(2z)=z$.} This is immediate since $2z$ is even.

\emph{(2) $b$ is odd and $T(b)=z$.} Since $m$ is even, $m-1$ is odd. This implies that $3^{m-1}\equiv3\pmod4$. 

Therefore, $3^{m-1}-1\equiv2\pmod4$ and $(3^{m-1}-1)/2 \equiv1\pmod2$, implying that $b$ is odd. As a result, $T(b) = 3b+1$.
\[
3b+1=\frac{3^m-3}{2}+1=\frac{3^m-1}{2}=z.
\]

These facts prove that $z$ has two distinct predecessors. The first is $2z=3^m-1$ and the second is $b = \frac{3^{m-1}-1}{2}$.

Now assume for the sake of contradiction that both $3^m-1$ and $3^{m-1}-1$ lie on cycles. This means that every iterate of $3^m-1$ and $3^{m-1}-1$ must belong to a cycle. Since $3^m-1$ is even, its first iterate is $\frac{3^m-1}{2}=z$. Since $3^{m-1}-1$ is even, its first iterate is $b = \frac{3^{m-1}-1}{2}$. As shown above, the first iterate of $b$ is $z$. Therefore, $z \in \orb(3^m-1)$ and $z \in \orb(3^{m-1}-1)$.

This means that $z$ belongs to a cycle, and both of its predecessors also belong to cycles. This contradicts lemma \ref{lem:unique-pred}, which proves that $z$ must have exactly one predecessor on a cycle. Therefore, at least one of $3^m-1$ and $3^{m-1}-1$ does not belong to a cycle.
\end{proof}

This lemma proves that $\Ee(y)$ is true for at least one of $3^m$ and $3^{m-1}$ when $m$ is an even integer. As a result, by multiplying and dividing the values that satisfy $\Ee(y)$, we can define all the powers of $3$. This is proven below.

\begin{definition}[Complete extraction formula]
\label{def:p3}
\begin{align}
\Pthree(y)&\equiv y=1\vee\Ee(y)\vee\exists w\;
\bigl(\Ee(w)\wedge(w=3y\vee y=3w)\bigr)
\end{align}
\end{definition}

\begin{theorem}[$\Pthree$ defines the powers of three]
\label{thm:p3}
\[
\{y\in\N:\mathfrak{R}\models\Pthree(y)\}=\{3^n:n\ge0\}.
\]
\end{theorem}

\begin{proof}
We prove the set equality $\{y\in\N:\mathfrak{R}\models\Pthree(y)\}=\{3^n:n\ge0\}$ by showing mutual inclusion in both directions.

\emph{($\supseteq$).} The exponent $n=0$ is supplied by the first disjunct $y=1$. For $n\ge1$, group the positive exponents into consecutive pairs
\[
\{1,2\},\ \{3,4\},\ \{5,6\},\ \dots,\ \{2k-1,2k\},\ \dots
\]
so that every positive exponent belongs to a pair whose larger member $m=2k$ is even. By Lemma ~\ref{lem:forced}, at least one member of $\{3^m-1, 3^{m-1}-1\}$ does not lie on a cycle.

If $3^m-1$ does not lie on a cycle, then $\Ee(3^m)$ holds by Proposition~\ref{prop:E} (since $m \ge 2$), so $3^m \in \Pthree$ via the second disjunct. Consequently, $3^{m-1} \in \Pthree$ via the third disjunct by setting $w=3^m$.

If instead $3^{m-1}-1$ does not lie on a cycle, then $m-1 \ge 2$ (since for $m=2$, $3^1-1=2$ lies on the trivial cycle $\{1,4,2\}$, forcing $3^2-1$ to be cycle-free). Thus $\Ee(3^{m-1})$ holds, so $3^{m-1} \in \Pthree$ via the second disjunct, and $3^m \in \Pthree$ via the third disjunct by setting $w=3^{m-1}$.

In all cases, both members of every pair belong to $\Pthree$, establishing $\{3^n:n\ge0\}\subseteq\Pthree$.

\emph{($\subseteq$).} Suppose $\Pthree(y)$ holds:
\begin{itemize}
  \item If the first disjunct holds, $y=1=3^0$.
  \item If the second disjunct holds, Proposition~\ref{prop:E} gives $y=3^m$ for some $m\ge2$.
  \item If the third disjunct holds, there exists $w$ with $\Ee(w)$ and either $w=3y$ or $y=3w$. Proposition~\ref{prop:E} gives $w=3^m$ for some $m\ge2$, forcing $y=3^{m-1}$ or $y=3^{m+1}$.
\end{itemize}
In every case, $y$ is a power of $3$, establishing $\Pthree(y) \subseteq \{3^n:n\ge0\}$.
\end{proof}

\section{Using $V_2$ and $P_3$ to Define Multiplication}
\label{sec:main}
\subsection{Defining Multiplication}

Using the formulas from earlier sections, we now apply B\'es' Theorem (Theorem~\ref{thm:bes}) to define multiplication for the structure $\mathfrak{R}$. 

\begin{proposition}[The hypotheses of Theorem~\ref{thm:bes} are met]
\label{prop:hyp-bes}
Take $k=2$, $\ell=3$, and $L=3^{\N}\subseteq\N^1$. Then all requirements of
Theorem~\ref{thm:bes} hold in $\mathfrak{R}$, with $V_2$ and $L$ given by $\Valtwo$ and
$\Pthree$ respectively.
\end{proposition}

\begin{proof}
We proceed by proving individually that each of the requirements of B\'es' Theorem are met.

\textbf{\emph{ 1. $k$ and $\ell$ are multiplicatively independent.}} The integers $2$ and $3$ are
multiplicatively independent: $2^a=3^b$ forces $a=b=0$ by unique factorisation.

\textbf{\emph{2. $V_k$ is available.}} 
Theorem~\ref{thm:bes} describes $V_k$ as the function mapping $0$ to $1$ and $x$ to the largest power of $k$ dividing $x$. In proposition~\ref{prop:val2}, it was proven that $\Valtwo$ defines the graph of the aforementioned function for $k=2$. Therefore, $V_2$ is available in $\mathfrak{R}$.

\textbf{\emph{3. $L\subseteq\N^n$ is $\ell$-recognizable.}}  In Theorem~\ref{thm:p3},
$3^{\N}$ is defined in $\mathfrak{R}$ by $\Pthree$. In base $3$ the elements of $3^{\N}$ are written $1,10,100,\dots$, i.e., the language
$1\,0^*$, which is regular. Hence $3^{\N}$ is $3$-recognizable. 

\textbf{\emph{4. $L$ is not definable in $(\N,+)$.}} By the Ginsburg-Spanier theorem (Theorem ~ \ref{thm:gs}), the subsets of $\N$ definable in $(\N,+)$ must be semilinear, implying they are eventually periodic. The gaps of $3^{\N}$ satisfy
$3^{n+1}-3^n=2\cdot3^n\to\infty$. Since the gaps are unbounded, $3^{\N}$ is not eventually periodic. Hence it
is not Presburger-definable.
\end{proof}

\begin{theorem}[Main Theorem]
\label{thm:main}
Multiplication is first-order definable in $\mathfrak{R}=(\N;0,1,+,\le,R)$. Consequently,
\[
\Th(\N;0,1,+,\le,R) \equiv_{\mathrm{T}} \Th(\N;0,1,+,\times,\le),
\]
that is, the first-order theory of Collatz reachability with addition is Turing-equivalent to True Arithmetic, and is therefore undecidable.
\end{theorem}

\begin{proof}
By Proposition~\ref{prop:hyp-bes}, the requirements of B\`es' theorem (Theorem~\ref{thm:bes}) hold with $k=2$, $\ell=3$, and $L=3^{\N}$. Since Theorem~\ref{thm:bes} states that multiplication is definable, there exists a formula $\mathrm{Mult}(a,b,c)$ in the language $\{0,1,+,\le,V_2,L\}$ defining the graph of multiplication $\{(a,b,c) \in \N^3 : a \cdot b = c\}$.

By Proposition~\ref{prop:val2} and Theorem~\ref{thm:p3}, substituting $\Valtwo$ for each $V_2$-atom and $\Pthree$ for each $L$-atom produces an $\Lang$-formula defining $a \cdot b = c$ in $\mathfrak{R}$. This proves that multiplication is first-order definable in $\mathfrak{R}$.

For the Turing equivalence proof:
\begin{enumerate}[label=(\roman*),leftmargin=*,itemsep=2pt,topsep=2pt]
  \item \textbf{Forward Reduction ($\operatorname{TA} \le_{\mathrm{T}} \Th(\mathfrak{R})$):} Since addition $+$ and multiplication $\times$ are both definable in $\mathfrak{R}$, every first-order sentence $\psi$ of True Arithmetic translates into a truth-preserving $\Lang$-sentence $\psi^*$ in $\mathfrak{R}$. Thus, an oracle for $\Th(\mathfrak{R})$ decides True Arithmetic.
  \item \textbf{Backward Reduction ($\Th(\mathfrak{R}) \le_{\mathrm{T}} \operatorname{TA}$):} We must show that an oracle for True Arithmetic can decide any sentence in $\Th(\mathfrak{R})$. Since $R(x,y)$ is recursively enumerable, the MRDP Theorem (Theorem ~\ref{thm:mrdp}) implies that it is definable in True Arithmetic. Thus, $R(x,y)$ is definable by a first-order arithmetic formula $\psi_R(x,y)$. By replacing each predicate $R(s,t)$ in an $\Lang$-sentence $\varphi$ with its True Arithmetic translation, $\psi_R(s,t)$, one can construct an arithmetic sentence $\varphi^\dagger$ such that $\mathfrak{R} \models \varphi$ iff $\varphi^\dagger$ is true in True Arithmetic. As a result, the True Arithmetic oracle on $\varphi^\dagger$ decides $\varphi$, establishing $\Th(\mathfrak{R}) \le_{\mathrm{T}} \operatorname{TA}$.
\end{enumerate}
Together, (i) and (ii) establish $\Th(\mathfrak{R}) \equiv_{\mathrm{T}} \operatorname{TA}$. Since True Arithmetic is undecidable \cite{kleene52}, $\Th(\mathfrak{R})$ is undecidable.
\end{proof}

\begin{remark}
    The connection between the MRDP Theorem and Collatz Reachability was established in Section ~\ref{sec:backward_reduction}.
\end{remark}

\begin{corollary}[Unprovable Statements in Formal Systems]
\label{cor:unprovable}
For every sound, effectively axiomatized formal system $S$ (such as Peano Arithmetic or $\mathrm{ZFC}$), there exists a true $\Lang$-sentence that is not provable in $S$.
\end{corollary}

\begin{remark}
    This corollary follows immediately from the connection between undecidability and unprovability highlighted in section \ref{sec:decidable} and explained by
    Kleene in \cite{kleene52}. 
\end{remark}

\section{Future Work}
\label{sec:future}

\subsection{A Path to Settling Collatz Decidability}

Recall that, in $\mathfrak{R}$, the Collatz Conjecture is expressed as a sentence belonging to the universal ($\Pi_1$) fragment: $\forall x\,\bigl(x\ge1\to R(x,1)\bigr)$. Theorem ~\ref{thm:main} establishes the \emph{theory level} undecidability of $\mathfrak{R}$. To settle the decidability of the Collatz Conjecture, this result must be narrowed to \emph{fragment-level}, specifically one must determine the decidability of the universal fragment. 

To do so, future work should aim to identify the \emph{minimal undecidable fragment} of $\mathfrak{R}$, the simplest quantifier fragment that can express multiplication. If the minimal  fragment exceeds the complexity of the universal fragment, the universal fragment must be decidable, implying that the Collatz Conjecture is decidable. 

On the other hand, if it is equally or less complex than the universal fragment, then the universal fragment is undecidable. This would not immediately prove the Collatz Conjecture to be undecidable, since it is simply a sentence in this fragment. In such a scenario, different model-theoretic methods would be required to advance the result. Such a result is interesting nonetheless, since it would prove that even the simplest sentences involving Collatz reachability are unprovable. 

Currently, the minimal undecidable fragment has two sources of quantifier complexity. The first is the constructions introduced in this paper, used to define the $2$-adic valuation and the powers of $3$. The second is the quantifier complexity of the construction in B\'es' Theorem, used to define multiplication given the $2$-adic valuation and the powers of $3$. Currently, the quantifier complexity of both these sources is unknown. By deriving bounds on which fragments the constructions in the paper and B\'es' theorem can belong to, one can bound the complexity of the minimal undecidable fragment.

\subsection{Generalization to other piecewise-affine maps}

It is of interest to know for which other maps the first-order reachability theory is undecidable. It
is likely that the dynamical principles used to extract the $2$-adic valuation and powers of $3$ can
be used to extract other multiplicatively independent valuation functions and sets, proving
undecidability for a broader family of reachability theories.


\end{document}